\documentclass[11pt,a4paper]{article}
\usepackage[margin=25mm,top=23mm,bottom=24mm]{geometry}
\usepackage{amsmath,amssymb,amsthm,lmodern,xcolor,graphicx}
\ifdefined\XeTeXversion
  \IfFileExists{lmroman8-italic.otf}{}{%
    \DeclareFontShape{TU}{lmr}{m}{it}{<->"[lmroman10-italic]:mapping=tex-text;"}{}}
\fi
\makeatletter
\newenvironment{placedfigure}{\par\addvspace{\intextsep}\noindent
  \begin{minipage}{\linewidth}\def\@captype{figure}}%
  {\end{minipage}\par\addvspace{\intextsep}}
\makeatother
\definecolor{sea}{HTML}{006C69}
\definecolor{ink}{HTML}{183348}
\definecolor{clay}{HTML}{A24120}
\usepackage[colorlinks=true,linkcolor=sea,citecolor=sea,urlcolor=sea]{hyperref}
\hypersetup{pdfauthor={Konstantinos Tsougkas},pdftitle={Non-degeneracy of the canonical harmonic structure on
Sierpinski gaskets in every dimension}}
\newtheorem{theorem}{Theorem}
\newtheorem{lemma}[theorem]{Lemma}
\newcommand{\one}{\mathbf{1}}
\newcommand{\R}{\mathbb R}
\newcommand{\sg}{\mathrm{SG}}
\newcommand{\head}[1]{\par\medskip\noindent\textbf{#1.}\enspace}
 \newcommand{\Cells}{\mathcal C_1}
\begin{document}
\setlength{\abovedisplayskip}{6pt plus 2pt minus 2pt}
\setlength{\belowdisplayskip}{6pt plus 2pt minus 2pt}
\setlength{\belowdisplayshortskip}{4pt plus 2pt minus 2pt}

\begin{center}
{\Large\bfseries Non-degeneracy of the canonical harmonic structure\\[4pt]
on Sierpi\'nski gaskets in every dimension\par}
\vspace{1em}
{\large K{\normalsize ONSTANTINOS} T{\normalsize SOUGKAS}\par}
\end{center}

\begin{abstract}
We prove that the canonical harmonic structure on the $d$-dimensional
level-$k$ Sierpi\'nski gasket is non-degenerate for every $d,k\geq2$. This answers a conjecture of Hino that had previously been established for all levels only in dimension two.
\end{abstract}

\noindent\textit{Keywords.} Sierpi\'nski gaskets, harmonic extension
matrices, non-degenerate harmonic structures, energy measures.

\section{Introduction}

It is known that a harmonic function on a connected domain in $\mathbb R^d$ that is
constant on some nonempty open subset must be constant throughout all the
domain \cite{ABR}. However, on certain self-similar fractals, a harmonic function may be constant
on a cell of some finite level while remaining nonconstant on the
entire fractal itself. In that case, we call the harmonic structure \emph{degenerate}
if such a function exists. Examples where this happens include the Vicsek set and
the Hexagasket (see, for example, \cite{S,T}).

Among the most widely studied self-similar sets in the
theory of analysis on fractals are the Sierpi\'nski gasket and many of its variants.
If we subdivide the sides of an equilateral triangle into
$k\geq2$ segments of equal length and retain the smaller
triangles with the same orientation as the original triangle, then
we obtain a family of self-similar sets known as the
Sierpi\'nski gaskets of level $k$. We can also do the same construction in higher dimensions by starting with a
regular $d$-simplex. We denote the resulting self-similar
sets by $\sg_k^{\,d}$, with the familiar Sierpi\'nski gasket
being $\sg_2^{\,2}$.

\begin{figure}[htbp]
\centering
\includegraphics{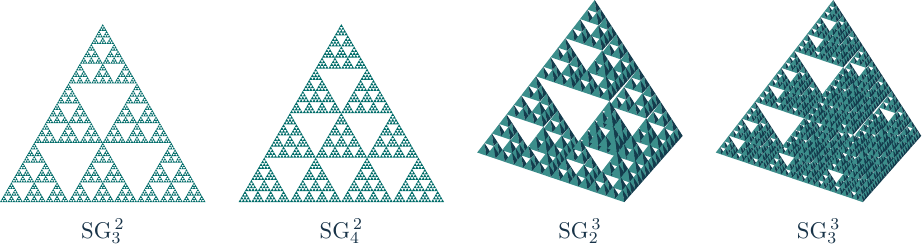}
\caption{Finite approximations of the planar Sierpi\'nski gaskets of
levels $3$ and $4$ (left) and the three-dimensional Sierpi\'nski
gaskets of levels $2$ and $3$ (right).}
\label{fig:gaskets}
\end{figure}

Hino conjectured in \cite{H} that the canonical harmonic
structure on $\sg_k^{\,d}$ is non-degenerate for every
$d,k\geq2$. The cases $k=2$ for arbitrary $d$, as well as
the case $d=k=3$, were already known by explicit computation of
the harmonic extension matrices. In \cite{T} it was proved that the conjecture is true for all two-dimensional
Sierpi\'nski gaskets by making use of Tutte's spring
embedding theorem \cite{Tu} (see also \cite{LLW,LV} on graph embeddings). A different proof of the
two-dimensional case was subsequently given by Cao and
Qiu \cite{CQ}. Both approaches however relied on the planarity of
the corresponding graph approximations, an argument that does not transfer in higher dimensions. In this paper we will prove Hino's conjecture in the affirmative for every dimension. Our main result is the following.

\begin{theorem}\label{thm:main}
\spaceskip=.25em plus .08em minus .10em\relax For all integers $d,k\geq2$, the canonical harmonic
structure on $\sg_k^{\,d}$ \mbox{is non-degenerate}.
\end{theorem}

A harmonic function on a Sierpi\'nski gasket can be completely and uniquely determined
by its boundary values. The harmonic extension matrix of a cell
maps these values to those at the corners of the cell. An alternative description of non-degeneracy is that we can recover the original boundary
values from the values on any cell, or equivalently, that every
harmonic extension matrix is invertible.

While being independently interesting in obtaining families of fractals that have non-degenerate harmonic structure, one additional motivation for studying non-degeneracy comes from the theory
of energy measures. By Theorem~\ref{thm:main} and Hino's more general theorem
\cite[Theorem~5.6]{H}, the energy measure of every nonconstant
harmonic function on $\sg_k^{\,d}$ is a minimal energy-dominant
measure for all $d,k\ge2$. In particular, the energy measures of
any two nonconstant harmonic functions on the same gasket are
mutually absolutely continuous. For further results on energy
measures on Sierpi\'nski gaskets, see \cite{AHS,BHS,H2,OT}.
For the ergodic properties of Kusuoka measures and the geometry
of the gasket in harmonic coordinates, see \cite{JOP} and
\cite{Ka,TC}, respectively.

Our proof in this paper uses the mean-value property on the first graph
approximation. A discrete maximum principle allows us then to determine
the signs of the deviations of certain harmonic functions from
their mean on each cell which will then be used to yield the invertibility of
the harmonic extension matrices.

\section{Geometry and harmonic extension}\label{sec:graph}
Let $S$ be a regular $d$-simplex in $\R^d$ and let $n=d+1$.
We call its vertices $q_1,\ldots,q_n$ the boundary points and
write $V_0=\{q_1,\ldots,q_n\}$. To construct the level-$k$ gasket,
take all distinct maps of the form
\[
 F:S\longrightarrow S,\qquad
 F(y)=\frac{y+q_{i_1}+\cdots+q_{i_{k-1}}}{k},
\]
where the indices $i_1,\ldots,i_{k-1}\in\{1,\ldots,n\}$ need not
be distinct. The image of $S$ under $F$ is the smaller simplex
$F(S)$ with vertices $F(q_1),\ldots,F(q_n)$. The gasket $K=\sg_k^{\,d}$ is the
unique nonempty compact set satisfying $K=\bigcup_F F(K)$.
Each map produces one of the smaller copies of the gasket in the
first subdivision. Here $k$ specifies how many equal parts we
divide each edge into, whereas the first level refers to the first
iteration of the construction. We call such a copy a first-level cell and write
$\Cells$ for the collection of all these cells $C=F(K)$.
Each cell is a translate of $K/k$, so its map $F_C$ is unique.
We write $\partial C$ for the distinguished boundary vertices
$F_C(V_0)$ of $C$, not its topological boundary. We order these
vertices according to their pre-images in $V_0$, so that
\[
 \partial C=F_C(V_0)=\{v_1(C),\ldots,v_n(C)\},
 \qquad v_i(C)=F_C(q_i).
\]
Throughout the entire paper, vertex indices range over $\{1,\ldots,n\}$
unless otherwise specified. The index $i$ labels both the
boundary vertex $q_i$ and the corresponding vertex $v_i(C)$ of
each~cell~$C$.

The gaskets $\sg_k^{\,d}$ can be approximated by a sequence of
finite graphs, often called pre-fractal graphs, one for each level of the construction. At each
level we join every pair of distinct boundary vertices of each
cell of that level. In this paper we use this graph-theoretic
approach and will work only with the first graph approximation.
For the dependence of analytic and probabilistic quantities
on the level of the gasket, see \cite{FT,HK}.

To obtain the vertices of the first-level graph, collect all the cell
corners, counting a shared corner only once. Thus
$V_1=\bigcup_{C\in\Cells}\partial C$.
Two distinct vertices $y,z$ are adjacent, written $y\sim z$, if they lie on the boundary of
a common cell. Thus each cell contributes a complete graph.

\head{Distances and neighboring cells}
For vertices $y,z\in V_1$, let $\operatorname{dist}(y,z)$ denote
the minimum number of edges in a path from $y$ to $z$ in the
first-level graph. The distance from a cell $C$ to a boundary
vertex $q_i$ is measured from the nearest corner of $C$
(Figure~\ref{fig:cells}), so
\[
 \operatorname{dist}(C,q_i)
 =\min_{v\in\partial C}\operatorname{dist}(v,q_i).
\]

\begin{placedfigure}
\centering
\includegraphics{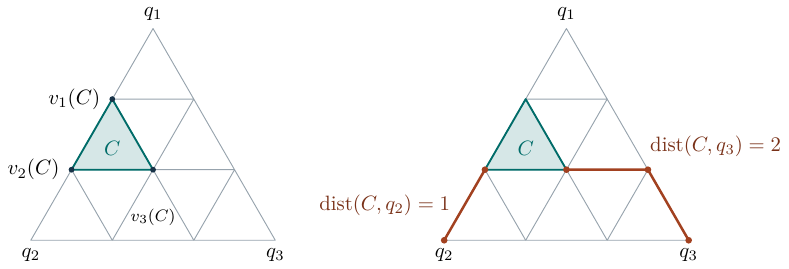}
\caption{An ordered cell and shortest paths to two boundary vertices for $k=3$.
The cell touches the side opposite $q_3$ and is two steps from $q_3$.}
\label{fig:cells}
\end{placedfigure}

All first-level cells are scaled copies of $K$ with the same
orientation. We call two distinct first-level cells $E, C$ neighboring
cells if they share a vertex, and will denote this by $E\sim C$.
The~\emph{degree} of $C$ is the number of its neighboring cells,
\[
 \deg(C)=\#\{E\in\Cells:E\sim C\}.
\]
For example, in the planar gasket with $k=4$, cells touching
two sides, one side or no sides have degree two, four and six,
respectively.

For distinct indices $a,b$, the vector $q_b-q_a$ points from
the boundary vertex $q_a$ toward $q_b$. We can move from one
cell to a neighboring cell by translating it by one first-level
edge length in such a direction. The displacement vector is
$\frac{q_b-q_a}{k}$.

Such a translation preserves the ordering of the vertices.
If $E$ is obtained from $C$ by this movement, then
\[
 v_i(E)=v_i(C)+\frac{q_b-q_a}{k}
\]
for every index $i$. In particular,
\[
 v_a(E)=v_a(C)+\frac{q_b-q_a}{k}=v_b(C).
\]
Thus the two cells share a vertex: the $b$th vertex of $C$
is the $a$th vertex of $E$.

The facet opposite $q_a$ is the convex hull of all boundary
vertices other than $q_a$. In the plane it is a side of the triangle,
and in three dimensions it is a triangular face of the tetrahedron.
If $C$ touches this facet, moving it one step in the direction
from $q_a$ toward $q_b$ would take it outside $S$. Otherwise,
the movement is possible.

For example, consider a cell $C$ in the planar gasket with
$k=4$ that touches only the side $q_1q_2$, opposite
$q_3$. It cannot move in either of the directions from
$q_3$ toward $q_1$ or $q_2$. It does not touch the other
two sides, so the four directions starting from $q_1$
or $q_2$ are possible.

We can also obtain the same information from the distances. A cell
touching the facet opposite $q_a$ is as far from $q_a$ as
a cell can be, namely $k-1$ steps. Every other cell is closer.

The following facts are immediate from the geometry of the
first-level graph, and we omit the proof.

\begin{lemma}[Geometry of the first-level graph]\label{lem:geometry}
The first-level graph is connected, and each edge belongs
to exactly one cell. Each boundary vertex $q_s\in V_0$
belongs to a unique first-level cell, which we denote by
$C_s$. The following properties hold.
\begin{enumerate}
\item Moving a cell one step in the direction from $q_a$
toward $q_b$, where $a\ne b$, is possible precisely when
the cell does not touch the facet opposite $q_a$.

Every cell other than $C$ containing the vertex $v_j(C)$
is obtained by moving $C$ one step in the direction from
some $q_a$ toward $q_j$, with $a\ne j$. Conversely, every
such possible movement produces a neighboring cell
containing $v_j(C)$.

\item For every $i$, we have $\operatorname{dist}(C,q_i)\le k-1$, with equality
precisely when $C$ touches the facet opposite $q_i$.

If $C\ne C_s$, there exists a neighboring cell $E$
one step closer to $q_s$ and no closer to any of the
other boundary vertices. That is,
\[
 \begin{aligned}
 \operatorname{dist}(E,q_s)&=\operatorname{dist}(C,q_s)-1,\\
 \operatorname{dist}(E,q_i)&\ge\operatorname{dist}(C,q_i)
 \quad\text{for }i\ne s.
 \end{aligned}
\]

\item For distinct indices $s,t$, let $\sigma$ be the
reflection interchanging the boundary vertices $q_s$
and $q_t$ and fixing the other boundary vertices.
We also use $\sigma$ to denote the induced permutation
of the vertex indices, so that
\[
 \sigma(s)=t,\qquad \sigma(t)=s,\qquad
 \sigma(i)=i\quad\text{for }i\notin\{s,t\}.
\]
Reflection sends the $i$th vertex of $C$ to the
$\sigma(i)$th vertex of $\sigma C$, that is,
$\sigma v_i(C)=v_{\sigma(i)}(\sigma C).$

The cell itself satisfies $\sigma C=C$ precisely when
$\operatorname{dist}(C,q_s)=\operatorname{dist}(C,q_t)$.
Furthermore, if $C$ is strictly closer to $q_s$ than to $q_t$
and a neighboring cell $E$ is strictly closer to $q_t$ than
to $q_s$, then the two cells are reflections of one another:
\[
 E=\sigma C.
\]
\end{enumerate}
\end{lemma}

\head{The graph Laplacian and harmonic extension}
For $f:V_1\to\R$, we define the graph Laplacian only at the
interior vertices of the graph,
\begin{equation}\label{eq:L}
 (\Delta f)(z)=\sum_{y\sim z}\bigl(f(z)-f(y)\bigr),
 \qquad z\in V_1\setminus V_0.
\end{equation}
We say that $f$ satisfies the \emph{mean-value property} at a
vertex $z$ if $f(z)$ is the arithmetic mean of its values at
the neighboring vertices. At an interior vertex this is equivalent
to $(\Delta f)(z)=0$. A \emph{harmonic extension} of prescribed
values on $V_0$ is a function $h:V_1\to\R$ taking those values
on $V_0$ and satisfying
\[
 (\Delta h)(z)=0\qquad\text{for }z\in V_1\setminus V_0.
\]

Such an extension exists and is unique \cite{DS}. For the canonical harmonic structure, all first-level
cells have the same energy scaling factor. By compatibility
of the graph energies \cite{Kig,K}, this extension coincides
with the restriction to $V_1$ of the harmonic function
on $K$ with the same boundary values.
For the Laplacian and its domain, see \cite{BST,TE}.
Strichartz and Tse \cite{ST} study the local behavior of smooth
functions for the energy Laplacian. For Taylor approximations,
splines and gradients on fractals, see \cite{STay,SU,TG}, respectively.

\head{Harmonic extension matrices}
The harmonic extension matrix $A_C$ maps the boundary
values to the values at the ordered vertices of $C$
\cite[Eq.~(4.5)]{H}:
\[
\begin{pmatrix}
h(v_1(C))\\
\vdots\\
h(v_n(C))
\end{pmatrix}
=
A_C
\begin{pmatrix}
h(q_1)\\
\vdots\\
h(q_n)
\end{pmatrix}.
\]

Let $h_j$ be the harmonic function on $V_1$ taking
the value $1$ at $q_j$ and $0$ at all other boundary
vertices. By linearity of harmonic extension, the
$j$th column of $A_C$ consists of the values of $h_j$
at the ordered vertices of $C$. Since constants extend
as constants, $A_C\one=\one$, where
$\one=(1,\ldots,1)^\top$.

A harmonic function is constant on a cell precisely when its
values at the corners of that cell agree. If $A_C$ is singular,
any nonzero vector in its kernel gives nonconstant boundary
values whose harmonic extension vanishes on $C$. Conversely,
if a nonconstant harmonic function is constant on $C$, subtracting
that constant gives a nonzero vector of boundary values in the
kernel of $A_C$.

\newpage
Harmonic extension repeats inside each cell \cite{H,K}. To find
the values on a cell of a higher level, we apply the first-level
matrices successively along the nested cells leading to it.
Thus every higher-level extension matrix is a product of first-level
matrices, and it suffices to prove that $A_C$ is invertible for
every $C\in\Cells$.
Products of harmonic extension matrices also arise in the study of
Dirichlet forms and derivatives on fractals \cite{Ku,PT}.

We now give a brief outline of the proof. Consider the
harmonic function which takes the values $1$ and $-1$ at two
boundary vertices $q_s$ and $q_t$, respectively, and vanishes at the
remaining ones. Its values on the boundary of $C$ are precisely the
entries of the difference of the $s$th and $t$th columns of $A_C$.
Suppose that $C$ is closer to $q_s$ than to $q_t$ in the first
graph approximation. We show that of the $d+1$ values on $C$ only
the one at the vertex corresponding to $q_s$ lies above their mean
and all the others lie strictly below it. When the two distances
are equal, the values at the remaining $d-1$ vertices coincide with
the mean.

In Section~\ref{sec:spectrum} we show how this comparison,
stated in Lemma~\ref{lem:mean}, allows us to prove the
invertibility of $A_C$. The argument proceeds by contradiction,
using the largest and smallest entries of a nonzero vector
in the left kernel of $A_C$. Section~\ref{sec:proof} is devoted to the proof of
the lemma. The main difficulty is that the mean itself changes
as we pass from one cell to a neighboring one. We overcome this
by summing the signed deviations from the cell mean over a subset
of the vertices and maximizing this sum over both the cell and
the subset. Varying the subset gives us control over the signs
of both the selected and the unselected deviations, as required
for the comparison in Lemma~\ref{lem:comparison}.

\section{Harmonic dipoles and invertibility}\label{sec:spectrum}
We study the difference of two columns of $A_C$ by comparing
its entries with their arithmetic mean.

For $h:V_1\to\R$ and $C\in\Cells$, write $(Mh)(C)$ for the mean of $h$ over the vertices of $C$ and
let the signed deviation $g_i(C)$ at the $i$th corner be given by
\[
 (Mh)(C)=\frac1n\sum_{j=1}^n h(v_j(C)),\qquad
 g_i(C)=h(v_i(C))-(Mh)(C).
\]
The deviations $g_i(C)$ sum to zero on each cell, so
\begin{equation}\label{eq:zerosum}
 \sum_{i=1}^n g_i(C)=0.
\end{equation}
To compare two boundary vertices, prescribe $1$ at $q_s$,
$-1$ at $q_t$ and zero at all the others. We call $q_s$
the positive pole and $q_t$ the negative pole.
For $s\ne t$, the resulting harmonic function,
called the harmonic dipole, is
\[
h_{st}=h_s-h_t.
\]

\medskip\noindent\begin{minipage}{\linewidth}
The following lemma is the key to the proof.
\begin{lemma}[Cell mean lemma]\label{lem:mean}
Let $s\ne t$ and take $h=h_{st}$ in the definition of $g_i(C)$.
For every $C\in\Cells$ with $\operatorname{dist}(C,q_s)\le \operatorname{dist}(C,q_t)$, we have
\[
 g_s(C)>0,\qquad g_t(C)<0,\qquad
 g_i(C)\le0\quad\text{for }i\notin\{s,t\}.
\]
For $i\notin\{s,t\}$ equality holds precisely when $\operatorname{dist}(C,q_s)=\operatorname{dist}(C,q_t)$.
\end{lemma}
\end{minipage}\par
\begin{placedfigure}
\centering
\includegraphics{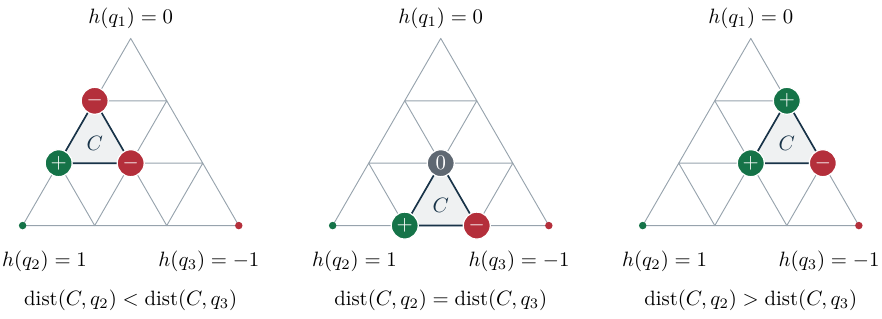}
\caption{The dipole $h=h_{23}$ on three cells for $k=3$. Here $s=2$
and $t=3$, so the positive pole is $q_2$ and the negative pole is
$q_3$. The symbols $+$, $-$ and $0$
mean above, below and equal to the shaded cell's own mean.
Follow the top vertex of each shaded triangle from left to right.
Its deviation $g_1(C)$ changes sign, while the deviations
$g_2(C)$ and $g_3(C)$ at the two lower vertices keep their signs.}
\label{fig:mean-signs}
\end{placedfigure}

Figure~\ref{fig:mean-signs} illustrates the three possibilities.
At $v_s(C)$ the dipole is always above the cell mean, and at
$v_t(C)$ it is always below. The other vertices lie strictly
below the mean when $C$ is closer to $q_s$, and exactly at the
mean when the distances agree. When $C$ is closer to $q_t$,
interchanging $s$ and $t$ and using $h_{ts}=-h_{st}$ shows that
the values at these other vertices lie strictly above the mean.

We are now ready to present the proof of our main theorem. The proof of the above key lemma will be given in the later section.
\begin{proof}[Proof of Theorem~\ref{thm:main}]
Fix a first-level cell $C$. Suppose, for the sake of
contradiction, that the harmonic extension matrix $A_C$
is singular. Then there exists a nonzero real vector
$u=(u_1,\ldots,u_n)^\top$ such that
$u^\top A_C=0.$

Since constants extend as constants, we have
$A_C\one=\one$. Consequently,
\[
 u^\top\one=u^\top A_C\one=0,
\qquad\text{and therefore}\qquad
 \sum_{i=1}^n u_i=0.
\]

Choose indices $s,t$ corresponding to the largest and
smallest entries of $u$, respectively, so that
\[
 u_s=\max_i u_i,\qquad
 u_t=\min_i u_i.
\]
Since $u$ is nonzero and its entries sum to zero, its
entries cannot all be equal. In particular, $u_s>u_t$.

By replacing $u$ with $-u$ and interchanging $s$ and $t$
if necessary, we may assume that
$\operatorname{dist}(C,q_s)\le \operatorname{dist}(C,q_t),$
as required by Lemma~\ref{lem:mean}.

Let $e_j$ denote the $j$th standard basis vector
of $\R^n$.
Recall that the harmonic dipole $h_{st}$ has boundary
data $e_s-e_t$. By the definition of the harmonic
extension matrix, we have
\[
 A_C(e_s-e_t)=
 \begin{pmatrix}
  h_{st}(v_1(C))\\
  \vdots\\
  h_{st}(v_n(C))
 \end{pmatrix}.
\]
Since $u^\top A_C=0$, it follows that
\[
 0
  =u^\top A_C(e_s-e_t)
 =u^\top
  \begin{pmatrix}
   h_{st}(v_1(C))\\
   \vdots\\
   h_{st}(v_n(C))
  \end{pmatrix}
 =\sum_{i=1}^n u_i h_{st}(v_i(C)).
\]

Since the entries of $u$ sum to zero, we can subtract
the cell mean from every dipole value without changing
this weighted sum. Recalling the definition
\[
 g_i(C)=h_{st}(v_i(C))-(Mh_{st})(C),
\]
we obtain
\[
 \begin{aligned}
  0
  &=\sum_{i=1}^n u_i h_{st}(v_i(C)) =\sum_{i=1}^n u_i
    \bigl(g_i(C)+(Mh_{st})(C)\bigr)\\
  &=\sum_{i=1}^n u_i g_i(C)
    +(Mh_{st})(C)\sum_{i=1}^n u_i =\sum_{i=1}^n u_i g_i(C).
 \end{aligned}
\]

These deviations are precisely the quantities controlled
by Lemma~\ref{lem:mean}. Moreover, since the deviations
sum to zero by \eqref{eq:zerosum}, we can also subtract
$u_s$ from every coefficient without changing the sum.
Thus
\[
 \begin{aligned}
  0
  &=\sum_{i=1}^n u_i g_i(C) =\sum_{i=1}^n u_i g_i(C)
    -u_s\sum_{i=1}^n g_i(C)\\
  &=\sum_{i=1}^n(u_i-u_s)g_i(C) =\sum_{i\ne s}(u_i-u_s)g_i(C).
 \end{aligned}
\]

By our choice of $s$ as an index attaining the maximum
entry of $u$, we have
\mbox{$u_i-u_s\le0$} for every $i$.
Furthermore, since $\operatorname{dist}(C,q_s)\le \operatorname{dist}(C,q_t)$,
Lemma~\ref{lem:mean} gives
$g_i(C)\le0$ for $i\ne s$,
with $g_t(C)<0$.

Consequently, every summand is nonnegative:
\[
 (u_i-u_s)g_i(C) \ge0
 \quad\text{for }i\ne s.
\]
In particular, the summand corresponding to $t$ is
strictly positive, since $u_t<u_s$ and $g_t(C)<0$.

Therefore,
\[
 \begin{aligned}
  0
  &=\sum_{i\ne s}(u_i-u_s)g_i(C)\\
  &=(u_t-u_s)g_t(C)
    +\sum_{i\notin\{s,t\}}(u_i-u_s)g_i(C)\\
  &\ge(u_t-u_s)g_t(C) >0,
 \end{aligned}
\]
which is a contradiction.

Thus $A_C$ is invertible. Since $C$ was an arbitrary
first-level cell, every first-level harmonic extension
matrix is invertible. The canonical harmonic structure
is therefore non-degenerate.
\end{proof}

\section{Proof of the cell mean lemma}\label{sec:proof}

The key idea in proving this lemma rests on the maximum principle argument and on three facts about
averaging over neighboring cells, comparing sums of deviations
and reflecting the harmonic dipole.

\subsection{Averaging and symmetry}
\setlength{\abovedisplayskip}{5pt plus 2pt minus 2pt}
\setlength{\belowdisplayskip}{5pt plus 2pt minus 2pt}

\head{Averaging over neighboring cells}\par\nopagebreak
For $h:V_1\to\R$, the cell mean $(Mh)(C)$ averages over the vertices
of a fixed cell. We introduce the average $(N_i h)(C)$ which keeps the index $i$ fixed
and ranges over the neighboring cells of $C$. Specifically,
\[
 (Mh)(C)=\frac1n\sum_{j=1}^n h(v_j(C)),\qquad
 (N_i h)(C)=\frac{1}{\deg(C)}\sum_{E\sim C}h(v_i(E)).
\]

Depending on the position of $C$, the corresponding
vertices $v_i(E)$ may account for all graph neighbors
of $v_i(C)$ or only some of them.
Figure~\ref{fig:neighbors} illustrates these two situations.

\begin{placedfigure}
\centering
\includegraphics{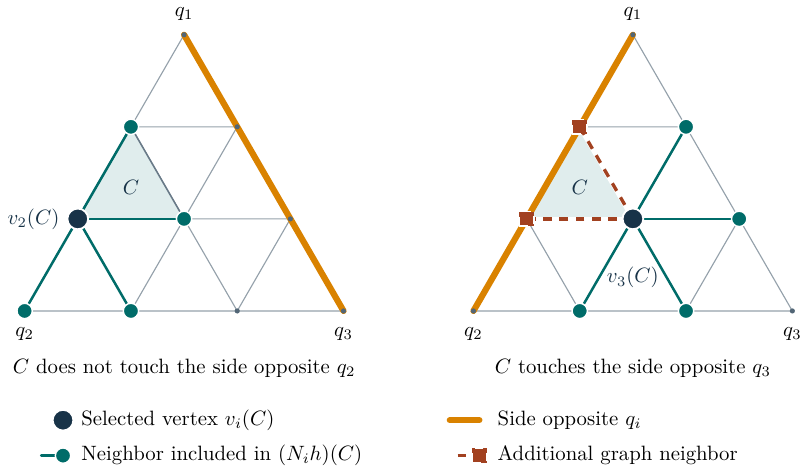}
\caption{The cell $C$ and its $\deg(C)=4$ neighboring cells are the
same in both panels ($k=3$). Only the selected vertex changes.
On the left, the four corresponding vertices $v_2(E)$ account for
all four graph neighbors of $v_2(C)$. On the right, the four
vertices $v_3(E)$ account for only four of the six graph neighbors
of $v_3(C)$. The dashed edges lead to the other two vertices of $C$,
which are absent from the average $(N_3 h)(C)$.}
\label{fig:neighbors}
\end{placedfigure}

\begin{lemma}[Averaging over neighboring cells]\label{lem:averaging}
Fix $i\in\{1,\ldots,n\}$. If $h$ satisfies the mean-value property at
$v_i(C)$, then
\begin{equation}\label{eq:averages}
 (N_i h)(C)=
 \begin{cases}
 h(v_i(C)) & \text{if } C \text{ does not touch the facet opposite } q_i,\\[6pt]
 h(v_i(C))+\dfrac{n}{\deg(C)} g_i(C) & \text{if } C \text{ touches the facet opposite } q_i.
 \end{cases}
\end{equation}
\end{lemma}

\begin{proof}
By Lemma~\ref{lem:geometry}, the graph neighbors of
$v_i(C)$ lying outside $C$ are precisely the corresponding
vertices $v_i(E)$ obtained by suitable translations of $C$
to neighboring cells. The other vertices of $C$ itself
are also reached by such translations if and only if
$C$ does not touch the facet opposite $q_i$.
Since distinct translations give distinct corresponding
vertices, no vertex is counted twice.

\noindent\textbf{Case 1.} If $C$ does not touch the facet opposite
$q_i$, the vertices $v_i(E)$, with $E\sim C$, are
precisely the graph neighbors of $v_i(C)$, each counted
once. By the mean-value property,
\[
(N_i h)(C)=h(v_i(C)).
\]

\noindent\textbf{Case 2.} If $C$ touches the facet
opposite $q_i$, the vertices $v_i(E)$, with $E\sim C$,
account for all graph neighbors of $v_i(C)$ except
the other $n-1$ vertices of $C$ itself.
By the mean-value property,
\[
h(v_i(C))=
\frac{\deg(C)(N_i h)(C)+
\displaystyle\sum_{j\ne i}h(v_j(C))}
{\deg(C)+n-1}.
\]
Multiplying by $\deg(C)+n-1$ and including the term
$j=i$ in the sum gives
\[
\begin{aligned}
\deg(C)(N_i h)(C)
&=(\deg(C)+n)h(v_i(C))-\sum_{j=1}^n h(v_j(C))\\
&=\deg(C)h(v_i(C))
+n\bigl(h(v_i(C))-(Mh)(C)\bigr)\\
&=\deg(C)h(v_i(C))+ng_i(C).
\end{aligned}
\]
Dividing by $\deg(C)$ gives
\[
(N_i h)(C)=h(v_i(C))+
\frac{n}{\deg(C)}g_i(C).\qedhere
\]
\end{proof}

In the second case of \eqref{eq:averages}, the difference
$(N_i h)(C)-h(v_i(C))$ has the same sign as the deviation
$g_i(C)=h(v_i(C))-(Mh)(C)$.

\head{Comparing groups of vertices}\par\nopagebreak
We now wish to compare how the values of $h$ on two groups of
vertices can change when we take the average over neighboring cells.
To divide the vertices of a cell $C$ into two non-empty
groups, we will choose a nonempty proper subset $J$ of the
index set $\{1,\ldots,n\}$.

Recall from Section~\ref{sec:graph} that the vertices of
each cell are indexed according to the boundary vertices
$q_1,\ldots,q_n$ of the gasket, through the correspondence
$v_i(C)=F_C(q_i)$.

The set $J$ therefore selects the vertices $v_i(C)$ with
$i\in J$, while its complement selects the remaining
vertices of $C$. Keeping $J$ fixed as we move between
cells allows us to compare corresponding groups of
vertices on different cells. The actual vertices do change
from cell to cell, but their indices on the other hand remain the same.

To measure the total signed deviation from the cell mean
at the selected vertices, we now define
\[
 G_J(C)=\sum_{i\in J}g_i(C).
\]
For each of the vertices of $C$, compare its value with the average of the
values at the corresponding vertices of neighboring cells. Suppose
that these averages are at least as large as the original values in
the first group and at most as large as the original values in the
second group.

Lemma~\ref{lem:comparison} below shows that under these assumptions,
the average of $G_J$ over the neighboring cells is at least as large
as $G_J(C)$. Moreover, if any one of the assumed inequalities is
strict, then the resulting inequality between $G_J(C)$ and the
average of $G_J$ over the neighboring cells is also strict.

\medskip\noindent\begin{minipage}{\linewidth}
\begin{lemma}[Comparison of two groups]\label{lem:comparison}
Let $J$ be a nonempty proper subset of $\{1,\ldots,n\}$. Suppose
that the averages over the neighbors of $C$ satisfy
\begin{equation}\label{eq:groups}
 (N_i h)(C)\ge h(v_i(C))\quad\text{for }i\in J,\qquad
 (N_j h)(C)\le h(v_j(C))\quad\text{for }j\notin J.
\end{equation}
Then
\begin{equation}\label{eq:comparison}
 G_J(C)\le\frac1{\deg(C)}\sum_{E\sim C}G_J(E).
\end{equation}
If any one of the inequalities in \eqref{eq:groups} is strict,
then \eqref{eq:comparison} is strict as well.
\end{lemma}
\end{minipage}\par

\begin{proof}
The cell mean may change as we move from one cell to another.
We therefore first express $G_J(C)$ entirely in terms of differences
between vertex values.

By the definitions of $G_J(C)$ and $g_i(C)$,
\[
\begin{aligned}
 G_J(C)
 &=\sum_{i\in J}g_i(C) =\sum_{i\in J}\bigl(h(v_i(C))-(Mh)(C)\bigr)\\
 &=\sum_{i\in J}h(v_i(C))-|J|(Mh)(C).
\end{aligned}
\]
Substituting the definition of the cell mean and multiplying by $n$
gives
\[
 nG_J(C)=n\sum_{i\in J}h(v_i(C))
       -|J|\sum_{j=1}^n h(v_j(C)).
\]
We absorb the factors $n$ and $|J|$ into the summations. Since
$h(v_i(C))$ does not depend on $j$, summing over $j=1,\ldots,n$
simply repeats it $n$ times. Similarly, since $h(v_j(C))$ does not
depend on $i$, summing over $i\in J$ repeats it $|J|$ times.
Thus we can combine the two terms into a single double sum
\[
 nG_J(C)=\sum_{i\in J}\sum_{j=1}^n
       \bigl(h(v_i(C))-h(v_j(C))\bigr).
\]

Splitting the inner sum according to whether $j$ belongs to $J$ gives
\[
\begin{aligned}
 nG_J(C)
 &=\sum_{i\in J}\sum_{j\in J}
    \bigl(h(v_i(C))-h(v_j(C))\bigr)\\
 &\quad+\sum_{i\in J}\sum_{j\notin J}
    \bigl(h(v_i(C))-h(v_j(C))\bigr).
\end{aligned}
\]
The first double sum vanishes by pairwise cancellation, since interchanging \(i\) and \(j\) reverses the sign of each summand. Dividing by $n$ leaves
\[
 G_J(C)=\frac1n\sum_{i\in J}\sum_{j\notin J}
       \bigl(h(v_i(C))-h(v_j(C))\bigr).
\]
Each remaining difference compares a value in the first group
with one in the second. The cell mean has disappeared.

Now fix $i\in J$ and $j\notin J$. By \eqref{eq:groups},
\[
 (N_i h)(C)\ge h(v_i(C)),\qquad
 (N_j h)(C)\le h(v_j(C)).
\]
Subtracting the second inequality from the first gives
\[
 (N_i h)(C)-(N_j h)(C)
 \ge h(v_i(C))-h(v_j(C)).
\]

The formula for $G_J(C)$ holds on every cell. Apply it to each
neighboring cell $E$, keeping the same set of indices $J$.
Since all sums are finite, we can change their order and average
each difference separately. This gives
\[
\begin{aligned}
 \frac1{\deg(C)}\sum_{E\sim C}G_J(E)
 &=\frac1{n\deg(C)}\sum_{E\sim C}\sum_{i\in J}\sum_{j\notin J}
   \bigl(h(v_i(E))-h(v_j(E))\bigr)\\
 &=\frac1n\sum_{i\in J}\sum_{j\notin J}
   \left(\frac1{\deg(C)}\sum_{E\sim C}h(v_i(E))
        -\frac1{\deg(C)}\sum_{E\sim C}h(v_j(E))\right)\\
 &=\frac1n\sum_{i\in J}\sum_{j\notin J}
   \bigl((N_i h)(C)-(N_j h)(C)\bigr).
\end{aligned}
\]
Applying the inequality for each pair of indices now yields
\[
 \frac1{\deg(C)}\sum_{E\sim C}G_J(E)
 \ge\frac1n\sum_{i\in J}\sum_{j\notin J}
    \bigl(h(v_i(C))-h(v_j(C))\bigr) 
 =G_J(C).
\]
This proves \eqref{eq:comparison}.

Finally, suppose that one of the inequalities in \eqref{eq:groups}
is strict. Since both groups are nonempty, we can pair the
corresponding index with any index in the other group. The resulting
difference increases strictly on average, while none of the other
differences decreases on average. Hence \eqref{eq:comparison} is
strict as well.
\end{proof}

\head{Symmetry of the harmonic dipole}\par\nopagebreak
For the remainder of this section fix $s\ne t$ and set $h=h_{st}$.
As in Lemma~\ref{lem:geometry}, $\sigma$ denotes both the reflection
interchanging $q_s$ and $q_t$ (Figure~\ref{fig:dipole-reflection})
and the corresponding permutation of the indices.
\begin{placedfigure}
\centering
\includegraphics{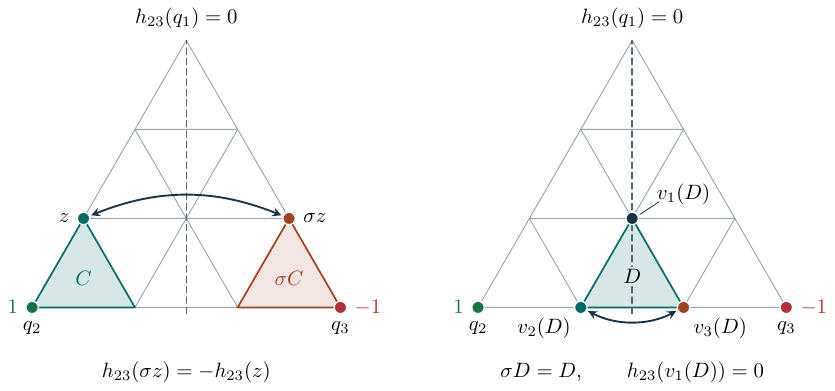}
\caption{Reflection across the dashed line for $k=3$, $s=2$ and
$t=3$. On the left, the dipole takes opposite values at the two
marked vertices of $C$ and $\sigma C$. On the right, reflection
fixes $D$ and exchanges $v_2(D)$ and $v_3(D)$. Their values cancel,
and the value at the fixed vertex $v_1(D)$ is zero. Thus the mean
on $D$ is zero as well.}
\label{fig:dipole-reflection}
\end{placedfigure}

\begin{lemma}[Symmetry of the harmonic dipole]\label{lem:dipole}
For every $z\in V_1$ we have $h_{st}(\sigma z)=-h_{st}(z)$. For every cell
$C$ and every index $i$,
\begin{equation}\label{eq:flip}
 g_i(\sigma C)=-g_{\sigma(i)}(C).
\end{equation}
In particular, if $\operatorname{dist}(C,q_s)=\operatorname{dist}(C,q_t)$, then
\[
 g_s(C)=-g_t(C),\qquad g_i(C)=0\quad\text{for }i\notin\{s,t\}.
\]
\end{lemma}

\begin{proof}
Reflection preserves adjacency, so $-h_{st}\circ\sigma$ is harmonic
at all interior vertices. It has the same boundary values as
$h_{st}$. Uniqueness of harmonic extension gives $h_{st}(\sigma z)=-h_{st}(z)$.
Reflection permutes the vertices according to
$v_i(\sigma C)=\sigma v_{\sigma(i)}(C)$, so it also reverses
the sign of the cell mean. Hence
\[
 \begin{aligned}
 g_i(\sigma C)
 &=h_{st}(v_i(\sigma C))-(Mh_{st})(\sigma C)\\
 &=-h_{st}(v_{\sigma(i)}(C))+(Mh_{st})(C) =-g_{\sigma(i)}(C).
 \end{aligned}
\]
When the distances agree, Lemma~\ref{lem:geometry} gives
$\sigma C=C$. Thus \eqref{eq:flip} gives $g_s(C)=-g_t(C)$
and $g_i(C)=-g_i(C)=0$ for every $i\notin\{s,t\}$.
\end{proof}

\head{Mean-value property at the boundary}\par\nopagebreak
For $i\notin\{s,t\}$, reflection fixes $q_i$ and its unique cell
$C_i$. Lemma~\ref{lem:dipole} gives $g_i(C_i)=-g_i(C_i)=0$.
Since the graph neighbors of $q_i$ are precisely the other
vertices of $C_i$, the mean-value property holds at $q_i$.

By the graph maximum principle, $h_{st}\le1$ everywhere,
and hence $g_s(C_s)\ge0$. If equality held, the mean-value
property would also hold at $q_s$. The function $h_{st}$
would then satisfy the mean-value property at every
vertex except $q_t$. By connectedness and the maximum
principle, it would be constant with value $h_{st}(q_t)=-1$,
contradicting $h_{st}(q_s)=1$.

Thus
\begin{equation}\label{eq:boundary-deviations}
 g_i(C_i)=0\quad\text{for }i\notin\{s,t\},\qquad
 g_s(C_s)>0.
\end{equation}

\newpage
\subsection{The maximum principle argument}

\begin{proof}[Proof of Lemma~\ref{lem:mean}]
We will maximize the sum $G_J(C)$ from Lemma~\ref{lem:comparison}
over both the cell $C$ and the group of indices $J$.
On a cell strictly closer to $q_s$ than to $q_t$,
we need to prove that $g_i(C)<0$ for every $i\ne s$.
Equivalently, we need to show that
\[
G_J(C)=\sum_{i\in J}g_i(C)<0
\]
for every nonempty subset $J$ excluding $s$.
Working with sums rather than individual deviations
will allow us to use Lemma~\ref{lem:comparison}
to compare neighboring cells.

On an equidistant cell, Lemma~\ref{lem:dipole}
already gives $g_i(C)=0$ for every $i\notin\{s,t\}$
and $g_s(C)=-g_t(C)$. It therefore suffices to prove
that $g_t(C)<0$.

These two situations motivate the following choice
of pairs over which we maximize. We call a pair
$(C,J)$ \emph{permitted} if and only if one of the following
conditions holds:
\begin{itemize}
\item $\operatorname{dist}(C,q_s)<\operatorname{dist}(C,q_t)$
and $\varnothing\ne J\subseteq\{1,\ldots,n\}\setminus\{s\}$.
\item $\operatorname{dist}(C,q_s)=\operatorname{dist}(C,q_t)$
and $J=\{t\}$.
\end{itemize}

Cells strictly closer to the negative pole are not
included in the maximization, since their deviations
are related by reflection to those of cells strictly
closer to the positive pole.

Our objective is therefore to prove that $G_J(C)<0$
for every permitted pair $(C,J)$. Note that $G_J(C)$
remains well defined even when the pair $(C,J)$
is not permitted.

In either case, once the required deviations $g_i(C)$ are negative,
$g_s(C)>0$ follows from~\eqref{eq:zerosum} and Lemma~\ref{lem:dipole}.

\head{Step 1. Choosing a maximizing pair}\par\nopagebreak
Suppose that Lemma~\ref{lem:mean} fails. By the preceding
reduction, $G_J(C)\ge0$ for some permitted pair $(C,J)$.

Let $(C_*,J)$ be a pair maximizing $G_J(C)$ over all
permitted pairs. Among all maximizing pairs, choose one
minimizing $\operatorname{dist}(C_*,q_s)$. By our assumption,
\[
G_J(C_*)\ge0.
\]

Suppose first that $\operatorname{dist}(C_*,q_s)<\operatorname{dist}(C_*,q_t)$. Since the selected
deviations $g_i(C_*)$ have a nonnegative sum $G_J(C_*)$, any negative term could be
removed without leaving the group empty. This would increase
the sum, contradicting maximality. Similarly, any unselected
positive deviation $g_j(C_*)$ with $j\ne s$ could be added
to increase the sum. Thus
\[
 g_i(C_*)\ge0\quad\text{for }i\in J,\qquad
 g_j(C_*)\le0\quad\text{for }j\notin J\text{ with }j\ne s.
\]
The same signs hold when the distances agree. In that case
$J=\{t\}$, so $g_t(C_*)=G_J(C_*)$ and all deviations $g_i(C_*)$ with $i\notin\{s,t\}$
vanish by Lemma~\ref{lem:dipole}.

\head{Step 2. Averaging over neighboring cells}\par\nopagebreak
We now keep $J$ fixed. To apply Lemma~\ref{lem:comparison},
we need to establish the inequalities in \eqref{eq:groups},
namely
\[
 (N_i h)(C_*)\ge h_{st}(v_i(C_*)) \quad\text{for }i\in J,\qquad
 (N_i h)(C_*)\le h_{st}(v_i(C_*)) \quad\text{for }i\notin J.
\]

By harmonicity and \eqref{eq:boundary-deviations},
the mean-value property holds at every vertex other
than the two poles. Since $C_*$ is at least as close
to the positive pole as to the negative pole, it
cannot contain $q_t$.

We can therefore apply Lemma~\ref{lem:averaging} at
every vertex $v_i(C_*)$ with $i\ne s$. By
\eqref{eq:averages}, the difference
$(N_i h)(C_*)-h_{st}(v_i(C_*))$
is either zero or $\frac{n}{\deg(C_*)}g_i(C_*)$.
The sign conditions established in \mbox{Step~1 thus give}
the required inequalities for every $i\ne s$.

Since $s\notin J$, it remains to establish
$(N_s h)(C_*)\le h_{st}(v_s(C_*)).$

If $C_*=C_s$, then $(N_s h)(C_*)$ is the average
over all graph neighbors of $q_s$. By
\eqref{eq:boundary-deviations},
\[
 (N_s h)(C_*)-h_{st}(q_s)
 =-\frac{n}{\deg(C_s)}g_s(C_s)<0.
\]

If $C_*\ne C_s$, the mean-value property holds at
$v_s(C_*)$. If the cell does not touch the facet
opposite $q_s$, Lemma~\ref{lem:averaging} gives equality.
Otherwise, the cell is as far as possible from the
positive pole and hence, by our choice of permitted
pairs, must be equidistant from the two poles.
Thus $J=\{t\}$, and by Lemma~\ref{lem:dipole},
\[
g_s(C_*)=-g_t(C_*)=-G_J(C_*)\le0.
\]
The desired inequality again follows from
Lemma~\ref{lem:averaging}.

Lemma~\ref{lem:comparison} now gives
\[
 G_J(C_*)\le
 \frac{1}{\deg(C_*)}\sum_{E\sim C_*}G_J(E),
\]
with strict inequality when $C_*=C_s$.

\head{Step 3. Bounding the neighboring sums}\par\nopagebreak
Keeping $J$ fixed, we claim that
\[
 G_J(E)\le G_J(C_*)
 \qquad\text{for every }E\sim C_*.
\]

The difficulty is that the permitted index sets depend on the
position of the cell relative to the poles. Although $(C_*,J)$
is permitted, $(E,J)$ need not be, so we cannot always appeal
directly to maximality. We distinguish three cases.

\medskip
\noindent\textbf{Case 1.} $\operatorname{dist}(E,q_s)<\operatorname{dist}(E,q_t)$.\par\nopagebreak

Since $J$ is nonempty and excludes $s$, the pair $(E,J)$ is
permitted. Hence $G_J(E)\le G_J(C_*)$ by maximality.

\medskip
\noindent\textbf{Case 2.} $\operatorname{dist}(E,q_s)=\operatorname{dist}(E,q_t)$.\par\nopagebreak

By Lemma~\ref{lem:dipole}, $g_i(E)=0$ for
$i\notin\{s,t\}$. Since $s\notin J$, we have
\[
G_J(E)=
\begin{cases}
g_t(E),&t\in J,\\
0,&t\notin J.
\end{cases}
\]
Since $(E,\{t\})$ is a permitted pair and
$G_J(C_*)\ge0$, maximality gives
\[
G_J(E)\le\max\{0,g_t(E)\}\le G_J(C_*).
\]

\medskip
\noindent\textbf{Case 3.} $\operatorname{dist}(E,q_s)>\operatorname{dist}(E,q_t)$.\par\nopagebreak

The neighboring cell is strictly closer to the negative
pole, so no pair involving $E$ is permitted in our
maximization. Its reflected cell $\sigma E$, however,
is strictly closer to the positive pole.

\begingroup\spaceskip=.31em plus .1em minus .16em\relax We first show that $g_t(E)\le G_J(C_*)$. By the
reflection identity \eqref{eq:flip} and the \mbox{zero-sum
identity~\eqref{eq:zerosum}},
\[
 \begin{aligned}
 g_t(E)
 &=-g_s(\sigma E)\\
 &=\sum_{i\ne s}g_i(\sigma E)\\
 &=G_{\{1,\ldots,n\}\setminus\{s\}}(\sigma E)\\
 &\le G_J(C_*).
 \end{aligned}
\]\endgroup
The last inequality follows from maximality, since
$\sigma E$ is strictly closer to the positive pole
and the index set consisting of all indices except
$s$ is permitted on this cell.

If $i\in J\setminus\{t\}$, then $C_*$ cannot be
equidistant from the two poles, since otherwise
$J=\{t\}$. Thus $C_*$ and $E$ are strictly closer
to opposite poles and, being neighboring cells,
satisfy $E=\sigma C_*$ by Lemma~\ref{lem:geometry}.

Since reflection fixes $i$, the reflection identity
and Step~1 give
\[
 g_i(E)=-g_i(C_*)\le0.
\]
Consequently,
\[
 G_J(E)\le\max\{0,g_t(E)\}\le G_J(C_*).
\]

\head{Step 4. Propagation of the maximum}\par\nopagebreak
Combining the bounds from Steps 2 and 3 gives
\[
 G_J(C_*)\le\frac{1}{\deg(C_*)}\sum_{E\sim C_*}G_J(E)\le G_J(C_*).
\]
No term exceeds $G_J(C_*)$, so equality of the average forces
$G_J(E)=G_J(C_*)$ for every neighbor. In particular, $C_*\ne C_s$,
since the first inequality would then be strict.

By Lemma~\ref{lem:geometry}, we can therefore choose a
neighboring cell $E$ one step closer to $q_s$ and no
closer to $q_t$. In particular, $E$ is strictly closer
to the positive pole than to the negative pole, so
$(E,J)$ is a permitted pair. Since $G_J(E)=G_J(C_*)$,
this contradicts our choice of $C_*$ as the closest
maximizing cell to $q_s$.

Hence $G_J(C)<0$ for every permitted pair $(C,J)$.
When $\operatorname{dist}(C,q_s)<\operatorname{dist}(C,q_t)$, taking the singleton set $J=\{i\}$
for each $i\ne s$ gives $g_i(C)<0$.
When $\operatorname{dist}(C,q_s)=\operatorname{dist}(C,q_t)$, taking $J=\{t\}$ gives $g_t(C)<0$,
while Lemma~\ref{lem:dipole} gives $g_i(C)=0$ for
$i\notin\{s,t\}$. In both cases, the zero-sum identity yields
\[
 g_s(C)=-\sum_{i\ne s}g_i(C)>0.\qedhere
\]
\end{proof}

\noindent A \href{https://github.com/Olack87/gasket-nondegeneracy/blob/0b4eafb62d5fa8e055746061a7afb5afb8a0d752/Certificate.lean}{formalization in Lean 4} for the first-level graph formulation of Theorem~\ref{thm:main} is available on GitHub.

\section*{Acknowledgments}
The author used AI tools to explore proof strategies, develop and simplify the exposition of the results and assist with the preparation of the figures. The author
takes full responsibility for the content of this paper.

\medskip
\noindent\begin{minipage}{\linewidth}
\small
Konstantinos Tsougkas\\
School of Engineering Science, University of Sk\"ovde, Sweden\\
\textit{Email:} \href{mailto:konstantinos.tsougkas@his.se}{konstantinos.tsougkas@his.se}
\end{minipage}

\begingroup\small
\begin{thebibliography}{99}
\setlength{\itemsep}{4pt}

\bibitem{ABR}
S. Axler, P. Bourdon and W. Ramey, \emph{Harmonic Function Theory}, second edition, Graduate Texts in Mathematics \textbf{137}, Springer, New York, 2001.

\bibitem{AHS}
J. Azzam, M. A. Hall and R. S. Strichartz, Conformal energy, conformal Laplacian, and energy measures on the Sierpi\'nski gasket, \emph{Trans. Amer. Math. Soc.} \textbf{360} (2008), no.~4, 2089--2130.

\bibitem{BHS}
R. Bell, C.-W. Ho and R. S. Strichartz,
Energy measures of harmonic functions on the Sierpi\'nski gasket,
\emph{Indiana Univ. Math. J.} \textbf{63} (2014), no.~3, 831--868.

\bibitem{BST}
O. Ben-Bassat, R. S. Strichartz and A. Teplyaev, What is not in the domain of the Laplacian on Sierpi\'nski gasket type fractals, \emph{J. Funct. Anal.} \textbf{166} (1999), no.~2, 197--217.

\bibitem{CQ}
S. Cao and H. Qiu,
The non-degeneracy of harmonic structures on planar Sierpi\'nski gaskets,
\emph{Anal. Theory Appl.} \textbf{36} (2020), no.~4, 510--516.

\bibitem{DS}
P. G. Doyle and J. L. Snell, \emph{Random Walks and Electric Networks}, Carus Mathematical Monographs \textbf{22}, Mathematical Association of America, Washington, DC, 1984.

\bibitem{FT}
U. Freiberg and C. Th\"ale, Exact computation and approximation of stochastic and analytic parameters of generalized Sierpi\'nski gaskets, \emph{Methodol. Comput. Appl. Probab.} \textbf{15} (2013), no.~3, 485--509.

\bibitem{HK}
B. M. Hambly and T. Kumagai, Asymptotics for the spectral and walk dimension as fractals approach Euclidean space, \emph{Fractals} \textbf{10} (2002), no.~4, 403--412.

\bibitem{H}
M. Hino,
Energy measures and indices of Dirichlet forms, with applications to
derivatives on some fractals,
\emph{Proc. Lond. Math. Soc.} (3) \textbf{100} (2010), no.~1, 269--302.

\bibitem{H2}
M. Hino,
Some properties of energy measures on Sierpinski gasket type fractals,
\emph{J. Fractal Geom.} \textbf{3} (2016), no.~3, 245--263.

\bibitem{JOP}
A. Johansson, A. \"Oberg and M. Pollicott, Ergodic theory of Kusuoka measures, \emph{J. Fractal Geom.} \textbf{4} (2017), no.~2, 185--214.

\bibitem{Ka}
N. Kajino, Analysis and geometry of the measurable Riemannian structure on the Sierpi\'nski gasket, in \emph{Fractal Geometry and Dynamical Systems in Pure and Applied Mathematics I. Fractals in Pure Mathematics}, Contemp. Math. \textbf{600}, Amer. Math. Soc., Providence, RI, 2013, 91--133.

\bibitem{Kig}
J. Kigami, Harmonic calculus on p.c.f. self-similar sets, \emph{Trans. Amer. Math. Soc.} \textbf{335} (1993), no.~2, 721--755.

\bibitem{K}
J. Kigami, \emph{Analysis on Fractals},
Cambridge Tracts in Mathematics \textbf{143},
Cambridge University Press, Cambridge, 2001.

\bibitem{Ku}
S. Kusuoka, Dirichlet forms on fractals and products of random matrices, \emph{Publ. Res. Inst. Math. Sci.} \textbf{25} (1989), no.~4, 659--680.

\bibitem{LLW}
N. Linial, L. Lov\'asz and A. Wigderson, Rubber bands, convex embeddings and graph connectivity, \emph{Combinatorica} \textbf{8} (1988), no.~1, 91--102.

\bibitem{LV}
L. Lov\'asz and K. Vesztergombi, Geometric representations of graphs, in \emph{Paul Erd\H{o}s and His Mathematics II}, Bolyai Soc. Math. Stud. \textbf{11}, J. Bolyai Math. Soc., Budapest, 2002, 471--498.

\bibitem{OT}
A. \"Oberg and K. Tsougkas,
The Kusuoka measure and the energy Laplacian on level-$k$ Sierpi\'nski gaskets,
\emph{Rocky Mountain J. Math.} \textbf{49} (2019), no.~3, 945--961.

\bibitem{PT}
A. Pelander and A. Teplyaev, Products of random matrices and derivatives on p.c.f. fractals, \emph{J. Funct. Anal.} \textbf{254} (2008), no.~5, 1188--1216.

\bibitem{STay}
R. S. Strichartz, Taylor approximations on Sierpi\'nski gasket type fractals, \emph{J. Funct. Anal.} \textbf{174} (2000), no.~1, 76--127.

\bibitem{S}
R. S. Strichartz, \emph{Differential Equations on Fractals: A Tutorial},
Princeton University Press, Princeton, NJ, 2006.

\bibitem{ST}
R. S. Strichartz and S. T. Tse, Local behavior of smooth functions for the energy Laplacian on the Sierpi\'nski gasket, \emph{Analysis (Munich)} \textbf{30} (2010), no.~3, 285--299.

\bibitem{SU}
R. S. Strichartz and M. Usher, Splines on fractals, \emph{Math. Proc. Cambridge Philos. Soc.} \textbf{129} (2000), no.~2, 331--360.

\bibitem{TG}
A. Teplyaev, Gradients on fractals, \emph{J. Funct. Anal.} \textbf{174} (2000), no.~1, 128--154.

\bibitem{TE}
A. Teplyaev, Energy and Laplacian on the Sierpi\'nski gasket, in \emph{Fractal Geometry and Applications: A Jubilee of Beno\^it Mandelbrot, Part 1}, Proc. Sympos. Pure Math. \textbf{72}, Amer. Math. Soc., Providence, RI, 2004, 131--154.

\bibitem{TC}
A. Teplyaev, Harmonic coordinates on fractals with finitely ramified cell structure, \emph{Canad. J. Math.} \textbf{60} (2008), no.~2, 457--480.

\bibitem{T}
K. Tsougkas,
Non-degeneracy of the harmonic structure on Sierpi\'nski gaskets,
\emph{J. Fractal Geom.} \textbf{6} (2019), no.~2, 143--156.

\bibitem{Tu}
W. T. Tutte, How to draw a graph,
\emph{Proc. Lond. Math. Soc.} (3) \textbf{13} (1963), 743--767.

\end{thebibliography}
\endgroup
\end{document}